\documentclass[12pt]{amsart}
\usepackage[margin=1.15in]{geometry}
\usepackage{amscd, amssymb, amsmath, wasysym}
\usepackage{graphicx}
\usepackage{amsfonts}
\usepackage{mathrsfs}    
\usepackage{eucal}     
\usepackage{latexsym}   
\usepackage{verbatim}   
\usepackage[all]{xy}   
\usepackage[dvipsnames]{xcolor}
\usepackage{bookmark}

 \usepackage{hyperref}
 \hypersetup{
     colorlinks=true,
     linkcolor=NavyBlue,
     filecolor=NavyBlue,
     citecolor = TealBlue,
     urlcolor=magenta,
  }

\newcounter{thmcounter}

\numberwithin{equation}{section}
\numberwithin{thmcounter}{section}

\newtheorem{theorem}[thmcounter]{Theorem}
\newtheorem{proposition}[thmcounter]{Proposition}
\newtheorem{lemma}[thmcounter]{Lemma}

\theoremstyle{definition}

\newtheorem{remark}[thmcounter]{Remark}

\newtheoremstyle{claim}{9pt}{3pt}{}{\parindent}{\bf}{.}{1em}{}

\theoremstyle{claim}

\newenvironment{namelist}[1]{%
\begin{list}{}
{
\settowidth{\labelwidth}{#1}%
\setlength{\labelsep}{0.3em}%
\setlength{\leftmargin}{\labelwidth}%
\addtolength{\leftmargin}{\labelsep}}}{%
\end{list}}

\newcommand{\sO}{\mathscr{O}}

\DeclareMathOperator{\coker}{coker}

\DeclareMathOperator{\Hom}{Hom}

\DeclareMathOperator{\pr}{pr}

\DeclareMathOperator{\rank}{rank}             

\newcounter{rkcounter}             % set remark counter
\begin{document}

\title[Counterexamples to Mukai's conjecture]{Counterexamples to Mukai's conjecture \\ on syzygies of algebraic varieties}

\author{Federico Caucci}
\address{Sapienza Universit\`{a} di Roma, Dipartimento di Scienze di Base e Applicate per l'Ingegneria, Via Antonio Scarpa 16, 00161 Roma, Italy}
\email{federico.caucci@uniroma1.it}

\author{Jinhyung Park}
\address{Department of Mathematical Sciences, KAIST, 291 Daehak-ro, Yuseong-gu, Daejeon 34141, Republic of Korea}
\email{parkjh13@kaist.ac.kr}

\date{\today}
%\subjclass[2020]{}
%\dedicatory{Dedicated to}
%\keywords{}
\thanks{F.C. was partially supported by  ``Ricerca Scientifica di Ateneo 2025'' of Sapienza University of Rome,  FinQuaAV project No. RP125199A4E9CD68.  
J.P. was partially supported by the National Research Foundation (NRF) funded by the Korea government (MSIT) (RS-2026-25478877 and RS-2026-25506097)
}

\begin{abstract} 
In this paper, we construct a smooth projective complex surface $S$ with an ample divisor $A$ such that $K_S + 5A$ is not normally generated. For each $n \geq 3$, we also show that there exists a smooth projective complex variety $Y$ of dimension $n$ with an ample divisor $H$ such that $K_Y + (n+2)H$ is not normally generated. These results provide counterexamples to Mukai's conjecture on syzygies of algebraic varieties in every dimension at least two.
\end{abstract}

\maketitle
%\tableofcontents

\section{Introduction}

In the early 1980s, Mark Green \cite{green} realized that classical results on equations defining algebraic varieties should be viewed as special cases of more general results on syzygies of algebraic varieties. Among other things, he generalized the classical results of Castelnuovo, Mattuck, Mumford, Saint-Donat, and Fujita concerning the equations defining algebraic curves as follows. Let $C$ be a smooth projective complex curve of genus $g$ and $L$ be a line bundle on $C$. If $\deg L \geq 2g+1+p$, then $L$ satisfies property $N_p$. For a very ample line bundle $L$ on a smooth projective complex variety $X$, we say that \emph{$L$ satisfies property $N_p$} if the first $p$ steps of the minimal graded free resolution of the section ring $R=R(X, L):=\bigoplus_{m \geq 0} H^0(X, L^m)$, regarded as a finitely generated graded module over $S:=\operatorname{Sym} H^0(X, L)$, are of the form
$$
 0 \longleftarrow R  \longleftarrow S  \longleftarrow  \bigoplus S(-2)  \longleftarrow \cdots \longleftarrow \bigoplus S(-p)  \longleftarrow  \bigoplus S(-(p+1)) \longleftarrow \cdots.
$$
Notice that $L$ satisfies property $N_0$ if and only if $L$ is normally generated, i.e., the multiplication map $S^m H^0(X, L) \to H^0(X, L^m)$ is surjective for every $m \geq 1$, and that $L$ satisfies property $N_1$ if and only if $L$ is normally generated and the homogeneous ideal $I_{X/\mathbf{P}^r}$ is generated by quadrics, where $|L|$ gives an embedding $X \subseteq \mathbf{P} H^0(X, L) = \mathbf{P}^r$. 
Moreover, by definition, $N_p$ implies $N_{p'}$ for all $0 \leq p' \leq p$. 
We refer to \cite{einlazbook} for background on syzygies of algebraic varieties. 

\medskip

In the late 1980s, Shigeru Mukai observed that line bundles satisfying the degree bound in Green's theorem are of the form $\sO_C(K_C + (3+p)A+B)$, where $A$ is an ample divisor and $B$ is a nef divisor on $C$. Motivated by Reider's theorem \cite{reider} and Fujita's conjecture \cite{fuconj}, he proposed the following conjecture for algebraic surfaces, and its generalization to arbitrary dimensions later came to be known as Mukai's conjecture (see \cite[p.362]{AS} and \cite[\S 4]{einlaz}). There are several versions of this conjecture, and we use the strongest one.

\subsection*{Mukai's Conjecture}
Let $X$ be a smooth projective complex variety of dimension $n$. Then $\sO_X(K_X + (n+2+p)A + B)$ satisfies property $N_p$, where $A$ is an ample divisor and $B$ is a nef divisor on $X$. 

\medskip

The conjecture has been extensively studied over nearly four decades. Ein--Lazarsfeld \cite{einlaz} proved that $\sO_X(K_X+(n+1+p)A+B)$ satisfies property $N_p$ when $A$ is very ample. Bangere--Lacini \cite{bala} extended this result to the case where $A$ is ample and base point free and $B=0$. For algebraic surfaces, Gallego--Purnaprajna \cite{gapu, gapuSurv} established Mukai's conjecture in a number of important cases. Furthermore, results of 
Gallego--Purnaprajna \cite{gapu} (see also  \cite{caucci}) and 
Agostini--K\"{u}ronya--Lozovanu \cite{akl}   show that Mukai's conjecture is known to hold in almost all cases when $K_S$ is numerically trivial.\footnote{The remaining bielliptic surface case has been completely resolved in the course of preparing the present paper. Details will be presented in a forthcoming paper.}
David Butler \cite{butler} and Euisung Park \cite{park1, park2} studied Mukai's conjecture in the setting of projective bundles. In particular, several examples of line bundles $\sO_X(K_X + (n+1+p)A)$ failing to satisfy property $N_p$ are constructed. On the other hand, Pareschi \cite{pareschi} established a stronger result for abelian varieties, which led to the development of the theory of M-regularity \cite{parepopa}, and  Caucci \cite{cauTAMS} recently proved an even stronger result for Kummer varieties.

\medskip

Although some important partial results appeared in the literature, Mukai's conjecture has remained extremely elusive over the years. The reason now appears to be the simplest. We construct a counterexample to Mukai's conjecture on an algebraic surface $S$ that is the product of a curve $C$ of genus $2$ and an elliptic curve $E$. This $S$ is a minimal surface of Kodaira dimension $1$. The curve $C$ depends on $E$, but $E$ can be chosen arbitrarily as long as it has no complex multiplication (see Section \ref{sec:main1}).

\begin{theorem}\label{thm:main1}
There exists a smooth projective complex surface $S$ with an ample divisor $A$ such that $\sO_S(K_S + 5A)$ does not satisfy property $N_0$.
\end{theorem}

This gives a counterexample to Mukai's conjecture in both cases $p=0, A=B$ and $p=1, B=0$. A very interesting feature of our construction is that $\sO_S(K_S+4A)$ satisfies property $N_0$ (Proposition \ref{prop:K_S+4A=N_0}). It is also possible to show that $\sO_S(K_S+(p+4)A)$ satisfies property $N_p$ for any $p \geq 2$, but we do not include the proof of this fact.
Instead, we construct an ample vector bundle $\mathcal{E}$ of rank $n-1$ on this algebraic surface $S$ such that the projective bundle $Y=\mathbf{P}(\mathcal{E})$ together with its tautological divisor $H$ provides a higher dimensional counterexample to Mukai's conjecture for $p=0$ and $B=0$ (see Section \ref{sec:main2}). 

\begin{theorem}\label{thm:main2}
For each $n \geq 3$, there exists a smooth projective complex variety $Y$ of dimension $n$ with an ample divisor $H$ such that $\sO_Y(K_Y + (n+2)H)$ does not satisfy property $N_0$.
\end{theorem}

Mukai's conjecture asks whether lower-degree syzygies become simpler as the positivity of an adjoint line bundle increases. In the setting of the conjecture, when $X$ is a surface, Beltrametti--Sommese \cite{belsom} proved that the line bundle $\sO_X(K_X+(n+2+p)A+B)$ is $(p+1)$-very ample, and the natural corresponding syzygy property is $N_p$. 
This kind of question was investigated for algebraic curves by Green--Lazarsfeld \cite{grelaz} in the 1980s, and this led them to formulate the secant conjecture as a refinement of Green's theorem mentioned above. Recently, a counterexample to this conjecture was announced in \cite{AFP}. This counterexample, together with ours to Mukai's conjecture, show that the most optimistic expectations concerning the relationship between the positivity of line bundles and their syzygies are not true. Nevertheless, the existence of a deep relationship between positivity of line bundles and syzygies is strongly supported by recent developments of asymptotic syzygies of algebraic varieties \cite{einlaz2, parkasy1, parkasy2}. The challenge is to reformulate these conjectures in a way that captures this relationship in its sharpest possible form.

\subsection*{Convention}
Throughout the paper, we work over the complex number field $\mathbf{C}$.

\subsection*{AI usage statement}
ChatGPT-6.3 Astra was used to assist with exploratory computations in the search for counterexamples, reference search, and interactive feedback on the manuscript. The paper has been completely written by the authors.

\medskip

\section{Proof of Theorem \ref{thm:main1}}\label{sec:main1}

\subsection{Preliminaries}\label{subsec:prelim} 
Let $\varphi \colon E' \to E$ be an isogeny of elliptic curves with $\deg \varphi = m$, and $\widehat{\varphi} \colon E \to E'$ be the dual isogeny, where we are identifying elliptic curves with their duals via principal polarizations. We have $\widehat{\varphi} \circ \varphi = [m]_{E'}$ and $\varphi \circ \widehat{\varphi}=[m]_E$. On the abelian surface $E' \times E$ with projection maps $\pr_1 \colon E' \times E \to E'$ and $\pr_2 \colon E' \times E \to E$, consider three elliptic curves
$$
F_{E'}:=\{ 0_{E'} \} \times E, ~~F_E:=E' \times \{ 0_E \}, ~~\Gamma_{\varphi}:=\{ (x , \varphi(x)) \mid x \in E'\} \subseteq E' \times E.
$$
For integers $a,b,c$, we define a divisor class
$$
[a, b, c]_{\varphi}:=\big[ a F_{E'} + c F_E + b(m F_{E'} + F_E - \Gamma_{\varphi}) \big] \in \operatorname{NS}(E' \times E). 
$$
For $D:=[a,b,c]_{\varphi}$ and $D':=[a',b',c']_{\varphi}$, we have
$$
D.D' = ac' + a'c - 2mbb' \quad \text{ and }~~\chi(\sO_{E' \times E}(D)) = \frac{D^2}{2}= ac-mb^2
$$
(see \cite[Proposition 23]{Kan}).
The divisor class $[a,b,c]_{\varphi}$ is ample if and only if $a>0$ and $ac-mb^2 > 0$ (see \cite[Proposition 2.4]{Sch}).
If both $E$ and $E'$ have no complex multiplication and $\Hom(E', E) = \mathbf{Z} \varphi$, then every class of $\operatorname{NS}(E' \times E)$ is of the form $[a,b,c]_{\varphi}$ (see \cite[Section 2]{Sch}).

\subsection{Construction}
Here we construct a smooth projective surface $S$ and an ample divisor $A$ on $S$ that provide a counterexample to Mukai's conjecture. We begin with an elliptic curve $E$ without complex multiplication, i.e., $\operatorname{End}(E) = \mathbf{Z}$. One can choose an isogeny $\varphi \colon E' \to E$ with $\deg \varphi = 7$. Note that $\operatorname{End}(E')=\operatorname{End}(E) = \mathbf{Z}$. For the abelian surface $$X:=E' \times E, $$ we set $$C_0:=[2,1,4]_{\varphi} \in \operatorname{NS}(X).$$ Then $C_0$ is ample with $C_0^2 = 2$, so $h^0(X, C_0) = 1$. Take an effective divisor $C$ on $X$ with $[C]=C_0$, that is, $C$ is a theta divisor on $X$. By adjunction,  
one has $p_a(C)=2$. 

\begin{lemma}
$C$ is a smooth curve. 
\end{lemma}

\begin{proof}
First, we claim that $\Hom(E', E) = \mathbf{Z} \varphi$. As $\operatorname{End}(E') = \mathbf{Z}$, we have $\widehat{\varphi} \circ \psi = [m]_{E'}$ for $\psi \in \Hom(E', E)$. Indeed, from $\deg \widehat{\varphi}=7$ and $\deg [m]_{E'}=m^2$, we may write $m=7m'$. Then $\widehat{\varphi} \circ \psi = [7m']_{E'} = [m']_{E'} \circ \widehat{\varphi} \circ \varphi = \widehat{\varphi} \circ (m' \varphi)$, so $\widehat{\varphi} \circ (\psi - m'\varphi)=0$. This means that $\operatorname{Im}(\psi - m' \varphi) \subseteq \ker (\widehat{\varphi})$. But $\ker (\widehat{\varphi})$ is finite, and hence, $\psi = m' \varphi$. This proves the claim. By \cite[Section 2]{Sch}, every class in $\operatorname{NS}(X)$ is of the form $D=[a,b,c]_{\varphi}$. Note that $C.D=2c+4a-14b$ is even and $C^2=2$. Thus $C$ is integral. As an abelian surface contains no singular integral curve of arithmetic genus $2$, the curve $C$ is smooth.
\end{proof}

Let $f \colon C \to \mathbf{P}^1$ be the hyperelliptic map. Choose a Weierstrass point $o \in C$ so that $K_C \sim 2o$. After replacing $C$ by $t_{-o}(C)$, where  $t_{-o} \colon X \to X$ is the translation by $-o$, we may assume that $o = 0_X$. We fix the Abel--Jacobi map $a \colon C_2 \to J(C)$ sending $x+y$ to $\sO_C(x+y-2o)$. 

\begin{lemma}
We have $J(C) = X$. More precisely, $(J(C), \Theta) \cong (X, C)$, where $\Theta$ is the theta divisor, which is the image of the map $j \colon C \to J(C)$ given by $x \mapsto x-o$.
\end{lemma}

\begin{proof}
The inclusion map $\iota \colon C \hookrightarrow X$ induces an isogeny $u \colon J(C) \to X$. Notice that $C- C = J(C)$. For $\alpha \in J(C)$, we may write $\alpha = \sO_C(x-y)$ for some $x,y \in C$. If $\alpha \in \ker(u)$, then 
$$
0_X = u(\alpha) = u(\sO_C(x-o)) - u(\sO_C(y-o)) = \iota(x)-\iota(y)
$$
so that $x=y$. Thus $u$ is an isomorphism. Notice that $u(\Theta) = C$.
\end{proof}

On the abelian surface $E \times E$, let
$$
\mathcal{P}:=\operatorname{add}^* 0_E - p_1^* 0_E - p_2^* 0_E, 
$$
where $\operatorname{add} \colon E \times E \to E$ is the addition map given by $(x,y) \mapsto x+y$ and $p_1 \colon E \times E \to E$ and $p_2 \colon E \times E \to E$ are the projection maps. Notice that $\sO_{E \times E}(\mathcal{P})$ is a Poincar\'e line bundle on $E \times E$ up to sign, and
\begin{equation}\label{Eq0:1}
\mathcal{P} \sim p_1^* 0_E + p_2^* 0_E - \Delta_E \equiv [0,1,0]_{\operatorname{id}_E},
\end{equation}
using notations as in Subsection \ref{subsec:prelim}.  
Let $s \colon X \to E$ be the group homomorphism given by $(x,y) \mapsto 2\varphi(x) + 5y$, and $$h:=s|_C \colon C \to E.$$

\begin{lemma}\label{lemma0.3}
$[s^* 0_E] = [28, 10, 25]_{\varphi}$, and $\deg h = 22$. 
\end{lemma}

\begin{proof}
Let $\overline{s} \colon E' \times E \to E \times E$ be the map given by $(x,y) \mapsto (2\varphi(x), 5y)$, so that $s = \operatorname{add} \circ \overline{s}$. We have $s^*0_E = \overline{s}^* p_1^* 0_E + \overline{s}^* p_2^* 0_E + \overline{s}^* \mathcal{P}$. Note that $\overline{s}^* p_1^* 0_E \equiv 28 F_{E'}$ and $\overline{s}^* p_2^* 0_E \equiv 25 F_E$. Since 
$\sO_{E \times E}(\mathcal{P})$ is a Poincar\'e line bundle, one has $([n]_E \times [m]_E)^* \mathcal{P} = nm \mathcal{P}$, and hence
$\overline{s}^* \mathcal{P} = 10(\varphi \times \mathrm{id}_E)^* \mathcal{P}
\equiv  10 (7F_{E'} + F_E - \Gamma_{\varphi})$
thanks to \eqref{Eq0:1}. 
% $\Gamma_{-\varphi} \equiv 7 F_{E'} + F_E +(7F_{E'} + F_E - \Gamma_{\varphi})$, 
It follows that
$$
[s^* 0_E] = 28F_{E'} + 25F_E + 10(7 F_{E'} + F_E - \Gamma_{\varphi}) = [28, 10, 25]_{\varphi}.
$$
For the last statement, we note that $\deg h = C.s^* 0_E = 22$. 
\end{proof}

We set
$$
S:= C \times E \quad \text{ and } \quad A:=\pr_1^* o + 89 \pr_2^* 0_E + 2 (h \times \operatorname{id}_E)^* \mathcal{P},
$$
where $\pr_1 \colon S \to C$ and $\pr_2 \colon S \to E$ are projection maps. 

\begin{lemma}\label{lem:A=ample}
$A$ is an ample divisor on $S$ with $A^2=2$. 
\end{lemma}

\begin{proof}
Since $[\mathcal P]=[0,1,0]_{\operatorname{id}_E}$ and $h^*0_E\equiv 22o$, we have 
\begin{equation}\label{eq:lemma2.4}
(h \times \operatorname{id}_E)^* [a,b,c]_{\operatorname{id}_E} = [22a\pr_1^* o  + c\pr_2^* 0_E + b (h \times \operatorname{id}_E)^* \mathcal{P}].
\end{equation}
Then,
$$
{[22A]}=(h\times\operatorname{id}_E)^*[1,44,22\cdot 89]_{\operatorname{id}_E}.
$$
As $h\times\operatorname{id}_E$ is a finite morphism, and 
$22\cdot 89-44^2=22$, 
the lemma follows. 
\end{proof}

\begin{remark}
The ample divisor $A$ is not base point free. Indeed, by  restricting $\sO_S(A)$ to $C \times \{0_E\}$ one gets $\sO_C(o)$, which is not globally generated over the curve $C$ of genus $2$.
This is necessary as, answering a question in \cite{einlaz}, a variant of Mukai's conjecture has recently been proved to be true in \cite{bala} when the divisor $A$ is ample \emph{and} base point free.
\end{remark}

\subsection{Proof}\label{subsec:proofofmain1}
Here we show that 
$$
L:=\sO_S(K_S + 5A)
$$
does not satisfy property $N_0$. By Reider's theorem, $L$ is very ample. The line bundle $L \boxtimes_E L = p_{13}^*L \otimes p_{23}^* L$ on $C^2 \times E$ descends to a line bundle $S_{2, L/E}$ on $C_2 \times E$ with $(q \times \operatorname{id}_E)^* S_{2, L/E} = L \boxtimes_E L$, where $q \colon C^2 \to C_2$ is the quotient map and $p_{13} \colon C^2 \times E \to S,~ (x,y,z) \mapsto (x,z)$ and $p_{23} \colon C^2 \times E \to S, ~(x,y,z) \mapsto (y,z)$ are projection maps (see, e.g., \cite{mattuck}). Then, the multiplication map $S^2 H^0(S, L) \to H^0(S, L^2)$ is factored as
$$
S^2 H^0(S, L) \longrightarrow H^0(C_2 \times E, S_{2,L/E}) \xrightarrow{~\rho~} H^0(S, L^2), 
$$
where the map $\rho$ can be identified with the global section map
$$
H^0(C_2 \times E, S_{2, L/E}) \longrightarrow H^0(\Delta_2 \times E, S_{2, L/E}|_{\Delta_2 \times E}) 
$$
associated to the short exact sequence
$$
0 \longrightarrow S_{2, L/E}(-\Delta_2 \times E) \longrightarrow S_{2, L/E} \longrightarrow S_{2, L/E}|_{\Delta_2 \times E} \longrightarrow 0.
$$
Note that $S_{2, L/E}|_{\Delta_2 \times E} = L^2$.
Therefore, 
it suffices to show that $\rho$ is not surjective.
%(actually,  the first map $S^2 H^0(S, L) \rightarrow H^0(C_2 \times E, S_{2,L/E})$ is  an isomorphism.)

\begin{lemma}
We have $H^1(C_2 \times E, S_{2, L/E})=0$. 
\end{lemma}

\begin{proof}
Since the map $(p_{13},p_{23})\colon C^2\times E\to S\times S$ given by $(x,y,z) \mapsto ((x,z), (y,z))$ is a closed embedding, $p_{13}^*A+p_{23}^*A$ is an ample divisor on $C^2 \times E$. We have
$$
L\boxtimes_E L=\sO_{C^2\times E}(K_{C^2\times E}+5p_{13}^*A+5p_{23}^*A).
$$
By Kodaira vanishing theorem, $H^1(C^2\times E,L\boxtimes_E L)=0$, and this implies the lemma. 
\end{proof}

Now, we only need to check that
$$
H^1(C_2 \times E, S_{2, L/E}(-\Delta_2 \times E)) \neq 0.
$$
For this purpose, consider $X \times E$ with projections $q_1 \colon X \times E \to X$ and $q_2 \colon X \times E \to E$ and the following  line bundle 
$$
\mathcal{N}:=\sO_{X \times E}(3q_1^* C + 890 q_2^* 0_E + 10 (s \times \operatorname{id}_E)^* \mathcal{P})
$$
on $X \times E$. Let $\overline{a}:=a \times \operatorname{id}_E \colon C_2 \times E \to X \times E$.
We consider the following three divisors on the second symmetric product $C_2$:
$$
S_{2, o}:=\{ o + x \mid x \in C\}, ~~\Delta_2:=\{2x \mid x \in C\},~~R:=\{x+y \mid x+y \sim K_C\}.
$$
Let $\delta_2$ be the integral divisor class on $C_2$ such that $\sO_{C_2}(-\delta_2)$ is the anti-invariant summand of the direct image of $\sO_{C^2}$ under the quotient map. Then $2\delta_2\sim\Delta_2$. Recall that $J(C)=X$, and that the Abel--Jacobi map $a \colon C_2 \to X$ is the blow-up of $X$ at $0_X$ with exceptional divisor $R=|K_C| \cong \mathbf{P}^1$. So $R \sim K_{C_2} = S_{2, K_C}(-\delta_2) = 2 S_{2, o}(-\delta_2)$. Note that $a^*C = S_{2,o} + R$. Thus 
$$
7S_{2, o} - \Delta_2 \sim 3S_{2, o} + 2R   
\sim 3a^* C - R.
$$

\begin{lemma}
We have $\overline{a}^* \mathcal{N}(-R \times E) = S_{2, L/E}(-\Delta_2 \times E)$.
\end{lemma}

\begin{proof}
Since $K_C\sim 2o$, we may write
$$
L=\sO_S(7\pr_1^*o+445\pr_2^*0_E+10(h\times\operatorname{id}_E)^*\mathcal P).
$$
Then
$$
\begin{aligned}
S_{2, L/E} &= \sO_{C_2 \times E}(7(S_{2, o} \times E) + 890 \overline{a}^* q_2^* 0_E + 10 \overline{a}^*(s \times \operatorname{id}_E)^* \mathcal{P}) \\
&= \overline a^*\mathcal N\otimes\sO_{C_2\times E}((7S_{2,o}-3a^*C)\times E).
\end{aligned}
$$
The assertion follows from $7S_{2,o}-\Delta_2\sim 3a^*C-R$.
\end{proof}

Thus, by considering the short exact sequence
$$
0 \longrightarrow \overline{a}^* \mathcal{N}(-R \times E) \longrightarrow \overline{a}^* \mathcal{N} \longrightarrow (\overline{a}^* \mathcal{N})|_{R \times E} \longrightarrow 0,
$$
 we reduce the problem to showing that the restriction map 
$$
r_{\mathcal{N}} \colon H^0(X \times E, \mathcal{N}) \longrightarrow H^0(X \times E, \mathcal{N}|_{\{0_X\} \times E})
$$
is not surjective. To this end, consider a line bundle $J_0$ on $X$ with $[J_0]=[3,2,10]_{\varphi}$. We have $J_0^2 = 4$ and $h^0(X, J_0)=2$. Note that $J_0$ is ample and its polarization type is $(1, 2)$, so it is
 not globally generated. After translating $J_0$, we may assume that $0_X \in \operatorname{Bs}|J_0|$. Put $\mathcal{B}:=\mathcal{N}^{-1} \otimes q_1^* J_0$. 

\begin{lemma}\label{lem:cohonXxE}
$(1)$ $h^1(X \times E, \mathcal{B}) \geq 10$.\\[3pt]
$(2)$ The restriction map $r_{\mathcal{B}} \colon H^1(X \times E, \mathcal{B}) \to H^1(\{0_X\} \times E, \mathcal{B}|_{\{0_X\} \times E})$ is injective.
\end{lemma}

\begin{proof}
$(1)$ For a fiber $F \cong X$ of $q_2$, we have $[\mathcal B^{-1}]_F = 3[C]-[J_0]=[3,1,2]_\varphi$. Thus $[\mathcal B^{-1}]_F^2 = -2$, so $H^0(F, \mathcal B^{-1}|_F)=0$. This implies $H^0(X\times E,\mathcal B^{-1})= H^0(E,{q_2}_* \mathcal B^{-1}) = 0$. By Serre duality, $H^3(X\times E,\mathcal B)=0$. We have
$$
[\mathcal{B}^{-1}] = q_1^* [\mathcal B^{-1}]_F + 890 q_2^* 0_E + 10 (s \times \operatorname{id}_E)^* \mathcal{P}. 
$$
Then 
\begin{align*}
[\mathcal{B}^{-1}]^3 &= 3 \cdot 890 (q_1^* [\mathcal B^{-1}]_F)^2. q_2^* 0_E + 3 \cdot 10^2 (q_1^* [\mathcal B^{-1}]_F).(s \times \operatorname{id}_E)^* \mathcal{P}^2 \\
&= 3 \cdot 890  [\mathcal B^{-1}]^2_F + 3 \cdot 10^2  ([\mathcal{B}^{-1}]_F . s^*0_E) \cdot \mathcal{P}^2      \\
&= - 3 \cdot 890 \cdot 2 +  3 \cdot 10^2 \cdot (-9) \cdot (-2)       
=60,
\end{align*}
where in the last equality we used Lemma \ref{lemma0.3}. 
By Riemann--Roch formula, we obtain
$$
\begin{aligned}
\chi(\mathcal B)=-\chi(\mathcal B^{-1}) = -\frac{1}{6} [\mathcal{B}^{-1}]^3 =  -10.
\end{aligned}
$$
This shows that $h^1(X\times E,\mathcal B)\geq 10$.

\medskip

\noindent $(2)$ On a fiber $F \cong X$ of $q_2$, we have $[(\mathcal{B}(-F_{E'} \times E))^{-1}]|_F = [4,1,2]_{\varphi}$, which is ample. By Kodaira vanishing, 
$$
H^0(F, \mathcal{B}(-F_{E'} \times E)|_F)=H^1(F, \mathcal{B}(-F_{E'} \times E)|_F)=0.
$$
Thus $H^1(X\times E,\mathcal B(-F_{E'}\times E))=0$ by cohomology and base change and the Leray spectral sequence, and so the restriction map
$$
H^1(X \times E, \mathcal B) \longrightarrow H^1(X \times E, \mathcal B|_{F_{E'}\times E})
$$
is injective. Now, notice that $s|_{F_{E'}} = [5]_{E}$ and $(3[C]-[J_0]).F_{E'}=2$. 
Then we see that $[(\mathcal B|_{F_{E'}\times E}(-\{0_X\}\times E))^{-1}] = [3,50,890]_{\operatorname{id}_E}$, which is ample. By Kodaira vanishing, $H^1(F_{E'} \times E, \mathcal B|_{F_{E'}\times E}(-\{0_X\}\times E))=0$. Thus the restriction map
$$
H^1(X \times E, \mathcal B|_{F_{E'}\times E}) \longrightarrow H^1(F_{E'} \times E, \mathcal{B}|_{\{0_X\} \times E})
$$
is injective. 
\end{proof}

By definition, $\mathcal{N}  \otimes \mathcal{B} = q_1^* J_0$. We have a commutative diagram
$$
\xymatrix@C=15pt{
H^0(X \times E, \mathcal{N}) \otimes H^1(X \times E, \mathcal{B}) \ar[r] \ar[d]_{r_{\mathcal{N}}  \otimes r_{\mathcal{B}} } & H^1(X \times E, q_1^* J_0) \ar[d]\\ 
H^0(\{0_X\} \times E, \mathcal{N}|_{\{0_X\} \times E}) \otimes H^1(\{0_X\} \times E, \mathcal{B}|_{\{0_X\} \times E}) \ar[r] & H^1(\{0_X\} \times E, (q_1^* J_0)|_{\{0_X\} \times E}).
}
$$
By the K\"{u}nneth formula, 
$$
H^1(X \times E, q_1^* J_0) = H^0(X, J_0) \otimes H^1(E, \sO_E).
$$
Since $0_X \in \operatorname{Bs}|J_0|$, it follows that the right vertical map is the zero map. Notice that $(q_1^*J_0)|_{\{0_X\} \times E} = \sO_E$ and the lower horizontal map is a perfect pairing by Serre duality. Then Lemma \ref{lem:cohonXxE} gives 
$$
\dim  \coker(r_{\mathcal{N}}) \geq \dim \mathrm{Im}(r_{\mathcal{B}}) = h^1(X \times E, \mathcal{B}) \geq 10.
$$
More precisely, we have
$$
\dim \coker \big(S^2 H^0(S,L) \longrightarrow H^0(S,L^2)\big) \geq 10.
$$
Therefore, $L$ does not satisfy property $N_0$, and this completes the proof of Theorem \ref{thm:main1}.

\medskip

Next, we show the following proposition, which asserts that the surface $S$ and the ample divisor $A$ verifies Mukai's conjecture for $p=0$ and $B=0$. 

\begin{proposition}\label{prop:K_S+4A=N_0}
The line bundle $M:=\sO_S(K_S+4A)$ on $S$ satisfies property $N_0$.
\end{proposition}

By Reider's theorem, $M$ is very ample. To prove Proposition \ref{prop:K_S+4A=N_0}, we only need to show that 
$$
K_{0,2}(S, M)=K_{0,3}(S, M)=0.
$$
We refer to \cite{einlazbook} and \cite{green} for basic notions on Koszul cohomology.
Note that $h^0(S,M)=372$ and $h^0(S,\omega_S)=2$. By the duality \cite[Theorem (2.c.6)]{green} and Green's vanishing theorem \cite[Theorem (3.a.1)]{green} (see also \cite[Theorems 5.1.18 and 5.3.1]{einlazbook}), we have 
$$
K_{0,3}(S, M)=K_{369, 0}(S, \omega_S; M)^{\vee}=0.
$$
Thus it suffices to check that $K_{0,2}(S, M)=0$, i.e., the multiplication map
$$
H^0(S, M) \otimes H^0(S, M) \longrightarrow H^0(S,M^2)
$$
is surjective. This map is factored as
$$
H^0(S, M) \otimes H^0(S, M) \longrightarrow H^0(C_2\times E,S_{2,M/E})
\longrightarrow H^0(S,M^2),
$$
where we are using notations as in Subsection \ref{subsec:proofofmain1}. 
The surjectivity of the first map follows from Lemma \ref{restriction}, and the surjectivity of the second map follows from Lemma \ref{vanishing}.

\begin{lemma}\label{restriction}
We have $H^1(S\times S,(M \boxtimes M)(-C^2\times \Delta_{E}))=0$.
\end{lemma}

\begin{proof}
Note that, thanks to \eqref{eq:lemma2.4},  $[22(4A-2\pr_2^*0_E)]=(h\times\operatorname{id}_E)^*[4,176,22\cdot 354]_{\operatorname{id}_E}$. As $[4,176,22\cdot 354]_{\operatorname{id}_E}$ is ample and $(h\times\operatorname{id}_E)$ is a finite morphism, we see that $4A-2\pr_2^*0_E$ is also ample. Now, we have $C^2 \times \Delta_E = (\pr_2 \times \pr_2)^{-1}(\Delta_E)$ on $S \times S$. Recall that $\Delta_E \sim 2p_1^*0_E+2p_2^*0_E-\operatorname{add}^*0_E$. Thus
$$
\begin{aligned}
&(M \boxtimes M)(-C^2 \times \Delta_E) \\
&= \omega_{S \times S} \otimes (\sO_S(4A-2\pr_2^*0_E)\boxtimes\sO_S(4A-2\pr_2^*0_E))\otimes (\pr_2 \times \pr_2)^* \sO_{E \times E}(\operatorname{add}^* 0_E).
\end{aligned}
$$
Then the assertion follows from Kodaira vanishing theorem.
\end{proof}

\begin{lemma}\label{vanishing}
We have $H^1(C_2\times E,S_{2,M/E}(-\Delta_2\times E))=0$.
\end{lemma}

\begin{proof}
Note that 
$$
M=\sO_S(6\pr_1^*o+356\pr_2^*0_E+8(h\times\operatorname{id}_E)^*\mathcal P).
$$
Since $7S_{2,o}-\Delta_2\sim 3a^*C-R$ and $a^*C=S_{2,o}+R$, we find $6S_{2,o}-\Delta_2\sim 2a^*C$. Then
$$
S_{2,M/E}(-\Delta_2\times E)
=\overline a^*\sO_{X\times E}(2q_1^*C+ 712q_2^*0_E + 
8(s\times\operatorname{id}_E)^*\mathcal P).
$$
Recall that $\overline{a} \colon C_2 \times E \to X \times E$ is the blow-up of $X \times E$ at $\{0_X\}\times E$. By the projection formula and Kodaira vanishing theorem, it is enough to show that $2q_1^*C+8(s\times\operatorname{id}_E)^*\mathcal P+712q_2^*0_E$ is ample on the abelian variety $X \times E$. 
 Let us call $(x, y, t)$ the three variables of $X \times E$ and
 consider the following three morphisms from $X \times E$ to $E$:
$$u(x, y, t) = \varphi(x), \quad v(x, y, t) = y, \quad w(x, y, t) = t.$$
Since we already know that $[C] \equiv 2 F_{E'} + 4 F_E + (\varphi \times \mathrm{id}_E)^* \mathcal{P}$, by pulling-back trought $q_1$ we get $q_1^*[C] \equiv \frac{2}{7} u^* 0_E +  4 v^* 0_E + (u, v)^* \mathcal{P}$. Moreover, 
$$
(s \times \mathrm{id}_E)^* \mathcal{P} = (2u + 5 v, w)^* \mathcal{P} \equiv 2 (u, w)^* \mathcal{P} + 5(v, w)^* \mathcal{P}.
$$
Therefore, the line bundle we are interested in is numerically equivalent to 
\begin{multline*}
\frac{4}{7} u^* 0_E + 8 v^* 0_E + 2 (u, v)^* \mathcal{P} + 16 (u, w)^*\mathcal{P} +40 (v, w)^*\mathcal{P} + 712 w^* 0_E \\ \equiv
\frac{1}{7} (2 u +7v+56w)^* 0_E + (v - 16 w)^* 0_E + 8 w^* 0_E,
\end{multline*}
where in the second line we used the fact that $(f+g)^* 0_E \equiv f^* 0_E + g^* 0_E + (f, g)^* \mathcal{P}$, $(nf)^* 0_E \equiv n^2 f^* 0_E$, and $([n]\times [m])^*\mathcal{P} = nm \mathcal{P}$.
 Let us consider the isogeny
 $$\psi \colon X \times E \longrightarrow E^3, \quad \psi = (2 u + 7v + 56 w, v - 16w, w),$$
and the ample divisor 
$$
H := p_1^* 0_E + 7p_2^* 0_E + 56 p_3^* 0_E
$$
on $E^3$. By construction, 
$$
\psi^* H \equiv 7  (\frac{1}{7} (2 u +7v+56w)^* 0_E + (v - 16 w)^* 0_E + 8 w^* 0_E),
$$
and so we get the ampleness of our original line bundle  $2q_1^*C+8(s\times\operatorname{id}_E)^*\mathcal P+712q_2^*0_E$. 
\end{proof}

\begin{remark}\label{rem:mukai_for_higher_p}
As was mentioned in the introduction, we can also show that the line bundle $\sO_S(K_S+(4+p)A)$ satisfies property $N_p$ for every $p \geq 2$. On the other hand, by slightly modifying our construction, we can obtain counterexamples to Mukai's conjecture on surfaces of general type, as well as counterexamples for $p=1$ in which property $N_0$ holds but $N_1$ does not hold. However, our method does not seem to construct counterexamples for $p \geq 2$. 
\end{remark}

\section{Proof of Theorem \ref{thm:main2}}\label{sec:main2}

\subsection{Construction} We begin with the algebraic surface $S$ constructed in Section \ref{sec:main1}. However, we need to consider slight modifications of the divisor $A$ and the line bundle $L$. For integers $a,b>0$, we define a divisor $A_a$ and a line bundle $L_{a,b}$ on $S$ by
$$
\begin{aligned}
A_a &:= \pr_1^*o + 22a^2 \pr_2^*0_E + a(h \times \operatorname{id}_E)^*\mathcal{P},\\
L_{a,b} &:= \sO_S(K_S+5A_a+b\pr_2^*0_E).
\end{aligned}
$$
Note that $A=A_2+\pr_2^*0_E$ and $L=L_{2,5}$. As in the proof of Lemma \ref{lem:A=ample}, we find
$$
[22A_a]=(h \times \operatorname{id}_E)^*[1,22a,(22a)^2]_{\operatorname{id}_E}.
$$
Thus $A_a$ is nef with $A_a^2=0$,  $A_a.\pr_2^*0_E=1$, and every positive linear combination of $A_a$ and $\pr_2^*0_E$ is ample.

\begin{lemma}\label{lem:dimcoker}
We have $\dim \coker \big(S^2 H^0(S,L_{a,b}) \rightarrow H^0(S,L_{a,b}^2)\big) \geq 5a^2-2b$.
\end{lemma}

\begin{proof}
We apply the argument of Subsection \ref{subsec:proofofmain1} with $L$ replaced by 
$$
L_{a,b}=\sO_S(7\pr_1^*o+(110a^2+b)\pr_2^*0_E
+5a(h\times\operatorname{id}_E)^*\mathcal P).
$$
As $5A_a+b\pr_2^*0_E$ is ample, Kodaira's vanishing theorem gives
$H^1(C_2\times E,S_{2,L_{a,b}/E})=0$. We set
$$
\mathcal N:=\sO_{X\times E}(3q_1^*C+(220a^2+2b)q_2^*0_E
+5a(s\times\operatorname{id}_E)^*\mathcal P)~~\text{and}~~\mathcal B:=\mathcal N^{-1}\otimes q_1^*J_0,
$$
where $J_0$ is a line bundle as in Subsection \ref{subsec:proofofmain1}. Then we have
$$
S_{2,L_{a,b}/E}(-\Delta_2\times E)
=\overline a^*\mathcal N(-R\times E).
$$
As in the proof of Lemma \ref{lem:cohonXxE} $(1)$, we have
$[\mathcal B^{-1}]_F=[3,1,2]_\varphi$ on each fiber $F$ of $q_2$,
so $H^3(X\times E,\mathcal B)=0$. Since
$$
{[\mathcal B^{-1}]}^3=3(220a^2+2b)(-2)+3(5a)^2(-9)(-2)=6(5a^2-2b),
$$
we get
$$
h^1(X\times E,\mathcal B)\geq-\chi(\mathcal B)=5a^2-2b
$$
by Riemann--Roch formula. 
In the proof of Lemma \ref{lem:cohonXxE} $(2)$, the divisor class
$[4,1,2]_\varphi$ is unchanged, while $[3,50,890]_{\operatorname{id}_E}$
is replaced by $[3,25a,220a^2+2b]_{\operatorname{id}_E}$, which is ample. 
Hence $r_{\mathcal B}$ is injective. Then the final argument in Subsection \ref{subsec:proofofmain1} give
$$
\dim\coker(r_{\mathcal N}) \geq h^1(X\times E,\mathcal B)\geq 5a^2-2b.
$$
Finally, we obtain
\[
\dim\coker\big(S^2H^0(S,L_{a,b})\longrightarrow H^0(S,L_{a,b}^2)\big)\geq 5a^2-2b. \qedhere
\]
\end{proof}

Let $n\geq 3$ be an integer, and set $c:=n-2$. Let $a$ be a multiple of $c$ with $a\geq 2c$. Following a classical construction of Narasimhan--Ramanan \cite[\S 3]{NR} (see also \cite[(2.1.a)]{B}), we may choose a connected cyclic \'etale cover
$\tau_c:\widetilde C_c\rightarrow C$
of degree $c$ and a line bundle $\xi_c\in\operatorname{Pic}^1 (\widetilde C_c)$ such that $\det(\tau_{c,*}\xi_c) =  \sO_C(o)$.
For $c=1$, we can take $\tau_1=\operatorname{id}_C$ and $\xi_1=\sO_C(o)$. Set $F_c:=\tau_{c,*}\xi_c$. Then $F_c$ has rank $c$ and degree $1$, and
$$
\tau_c^*F_c =  \bigoplus_{\sigma\in\operatorname{Gal} (\tau_c)}
\sigma^*\xi_c.
$$
One has $\sigma^* \xi_c \equiv \frac{1}{c}\tau_c^*o$.

\medskip

Notice that $\frac{1}{c}(A_a-\pr_1^*o)$ is an integral divisor on $S$. Consider the vector bundle 
$$
\mathcal{E}=\mathcal{E}_{a,c}:=\sO_S(A_a+\pr_2^*0_E) \oplus \left(\pr_1^*(F_c)\otimes
\sO_S\left(\frac{1}{c}(A_a-\pr_1^*o)+\pr_2^*0_E\right)\right)
$$
on $S$ with
$$
\rank \mathcal{E}=c+1=n-1 \quad \text{ and } \quad
\det \mathcal{E}=\sO_S(2A_a+(c+1)\pr_2^*0_E), 
$$
and let $Y=Y_{a,c}:=\mathbf{P}(\mathcal{E}_{a,c})$ be the projective bundle with canonical projection $\pi \colon Y \to S$ and tautological divisor $H=H_{a,c}$, i.e., $\sO_Y(H)=\sO_{\mathbf{P}(\mathcal{E}_{a,c})}(1)$. Then $Y$ is a smooth projective variety of dimension $n$. We identify $S$ with the section of $\pi$ given by the projection $\mathcal{E} \to \sO_S(A_a+\pr_2^*0_E)$. Thus $H|_S \sim A_a+\pr_2^*0_E$.

\begin{lemma}
$H$ is an ample divisor on $Y$ with $H^n=2n$, and $H-\pi^*\pr_2^*0_E$ is nef.
\end{lemma}

\begin{proof}
Note that $(\tau_c \times \operatorname{id}_E)^* \mathcal{E}(-\pr_2^*0_E)$ is a direct sum of line bundles numerically equivalent to $(\tau_c \times \operatorname{id}_E)^* A_a$ and $\frac{1}{c} (\tau_c \times \operatorname{id}_E)^* A_a$, which are nef and become ample after adding $(\tau_c \times \operatorname{id}_E)^* \pr_2^*0_E$. Thus $H-\pi^*\pr_2^*0_E$ is nef, and $H$ is ample.
It is easy to see that $(H-\pi^*\pr_2^*0_E)^n=0$. Since $(\pi^*\pr_2^*0_E)^2=0$, it follows that
\[
H^n=nH^{n-1}.\pi^*\pr_2^*0_E=n(2A_a+(c+1)\pr_2^*0_E).\pr_2^*0_E=2n. \qedhere
\]
\end{proof}

\begin{remark}
The ample divisor $H$ is not base point free. Indeed, consider
$C\times\{0_E\}\subseteq S\subseteq Y$. Since $H|_S\sim A_a+\pr_2^*0_E$
and $\sO_{E \times E}(\mathcal P)|_{E \times \{0_E\}} \cong \sO_E$, we have
$\sO_Y(H)|_{C\times\{0_E\}}\cong\sO_C(o)$, which is not globally generated.
\end{remark}

\subsection{Proof} 
Here we show that 
$$
L_Y:=\sO_Y(K_Y+(n+2)H)=\sO_Y(3H)\otimes\pi^*(\omega_S\otimes\det\mathcal{E})
$$
does not satisfy property $N_0$. As $H|_S \sim A_a+\pr_2^*0_E$, we have
$$
\begin{aligned}
L_Y|_S = \sO_S(3A_a+3\pr_2^*0_E)\otimes\omega_S\otimes\det\mathcal{E} = \sO_S(K_S+5A_a+(c+4)\pr_2^*0_E)=L_{a,n+2}.
\end{aligned}
$$

\begin{lemma}
$L_Y$ is very ample.    
\end{lemma}

\begin{proof}
The fiber of $\pr_2\circ\pi:Y\to E$ over $t\in E$ is $\mathbf{P}(\mathcal{E}|_{C\times\{t\}})$ with canonical projection $\pi_t:\mathbf{P}(\mathcal{E}|_{C\times\{t\}})\to C$. Note that
$$
\pi_{t,*}\big(L_Y|_{\mathbf{P}(\mathcal{E}|_{C\times\{t\}})}\big)
= S^3(\mathcal{E}|_{C\times\{t\}})\otimes\omega_C
\otimes\det(\mathcal{E}|_{C\times\{t\}}).
$$
Since $\tau_c^*(\mathcal{E}|_{C\times\{t\}})$ is a direct sum of one line bundle of degree $c$ and $c$ line bundles of degree $1$, the minimum slope of $\mathcal{E}|_{C\times\{t\}}$ is $\frac{1}{c}$.
As $\deg(\mathcal{E}|_{C\times\{t\}})=2$, the minimum slope of $\pi_{t,*}\big(L_Y|_{\mathbf{P}(\mathcal{E}|_{C\times\{t\}})}\big)$ is $\frac{3}{c} + 4> 4 = \deg K_C+2$. By \cite[Lemma 3.1(1)]{park1}, $L_Y$ is  very ample on each fiber of $\pr_2\circ\pi$.
Since $H-\pi^*\pr_2^*0_E$ is nef, both $(n+2)H-\pi^*\pr_2^*t$ and $(n+2)H-\pi^*\pr_2^*(t+y)$ are ample for all $t,y \in E$. By Kodaira vanishing theorem, we have
$$
H^1(Y,L_Y(-\pi^*\pr_2^*t))=H^1(Y,L_Y(-\pi^*\pr_2^*(t+y)))=0.
$$
By the first vanishing and the argument above, $L_Y$ is globally generated. Moreover, it separates every subscheme of length $2$ contained in a fiber of $\pr_2 \circ \pi$. Any other subscheme of length $2$ maps isomorphically onto a divisor $t+y$ on $E$, where $t$ and $y$ need not be distinct. Take a global section of $L_Y$ not vanishing at any point of the subscheme. Multiplying its restriction to $\pi^*\pr_2^*(t+y)$ by the pullbacks of functions on $t+y$, we get all sections of $L_Y$ on the subscheme. By the second vanishing, these sections lift to $Y$. This shows that $L_Y$ is very ample.
\end{proof}

Now, for every $m \geq 1$, we have a commutative diagram
$$
\xymatrix{
S^m H^0(Y,L_Y) \ar[r] \ar[d] & H^0(Y,L_Y^m) \ar[d]\\
S^m H^0(S,L_{a,n+2}) \ar[r] & H^0(S,L_{a,n+2}^m),
}
$$
where the horizontal maps are multiplication maps and the vertical maps are restriction maps. Since 
$$
\pi_*L_Y^m=S^{3m}\mathcal{E}\otimes(\omega_S\otimes\det\mathcal{E})^m \quad \text{and} \quad L_{a,n+2} = \sO_S(3A_a+3\pr_2^*0_E)\otimes (\omega_S\otimes\det\mathcal{E}),
$$
the right vertical map is induced by the projection to the first direct summand
$$
S^{3m}\mathcal{E} \longrightarrow \sO_S(3m(A_a+\pr_2^*0_E)).
$$
The inclusion of the first summand of $\mathcal{E}$ splits both vertical maps compatibly with multiplication. Thus the cokernel of the lower horizontal map is a direct summand of the cokernel of the upper horizontal map. For $m = 2$, by Lemma \ref{lem:dimcoker}, we obtain 
$$
\dim \coker \big(S^2 H^0(Y,L_Y) \longrightarrow H^0(Y,L_Y^2)\big) \geq 5a^2-2(n+2) \geq 20(n-2)^2-2(n+2)>0.
$$
Therefore, $L_Y$ does not satisfy property $N_0$, and this finishes the proof of Theorem \ref{thm:main2}.

\begin{remark}
When $n=3$, we can show that $\sO_{Y}(K_Y + (n+2+p)H_Y)$ satisfies property $N_p$ for every $p \geq 1$. However, we do not know whether the same holds for $n \geq 4$. 
\end{remark}

%\medskip

%%%%%%%%%%%%%%%%%%%%%%%%%%%%%%%%%%%%%%%%%%%%%%%%%%
%\bibliographystyle{ams}
%%%%%%%%%%%%%%%%%%%%%%%%%%%%%%%%%%%%%%%%%%%%%%%%%%

\end{document}